\documentclass[10pt,a4paper]{amsart}

\usepackage[T1]{fontenc}
\usepackage{microtype}
\usepackage{mathtools,amssymb,amsthm}
\usepackage{stmaryrd}
\usepackage{graphicx}
\usepackage{xcolor}
\usepackage{enumitem}
\usepackage{tikz}

\definecolor{linkred}{rgb}{0.55,0,0}
\definecolor{citedarkgreen}{rgb}{0,0.40,0}
\usepackage[
  colorlinks=true,
  linkcolor=linkred,
  citecolor=citedarkgreen,
  urlcolor=linkred
]{hyperref}
\usepackage[nameinlink,noabbrev]{cleveref}

\numberwithin{equation}{section}

\theoremstyle{plain}
\newtheorem{thm}{Theorem}[section]
\newtheorem{lem}[thm]{Lemma}

\newtheorem{claim}[thm]{Claim}

\theoremstyle{definition}

\theoremstyle{remark}

\newcommand{\R}{\mathbb{R}}

\newcommand{\N}{\mathbb{N}}

\newcommand{\Rm}{\mathrm{Rm}}
\newcommand{\Ric}{\mathrm{Ric}}

\DeclareMathOperator{\inj}{inj}

\newcommand{\avint}{\mathchoice
  {\mathop{\kern0pt\textstyle\int}\limits\!\!-}
  {\mathop{\kern0pt\textstyle\int}\!\!-}
  {\mathop{\kern0pt\scriptstyle\int}\!\!-}
  {\mathop{\kern0pt\scriptscriptstyle\int}\!\!-}}

\newcommand{\eps}{\varepsilon}

\newif\ifdraft
\drafttrue 

\ifdraft
  \newcommand{\cmt}[1]{\textcolor{red!60!black}{\textbf{[LP:} #1\textbf{]}}}
  \newcommand{\bcmt}[1]{\textcolor{blue!60!black}{\textbf{[Comment:} #1\textbf{]}}}
\else
  \newcommand{\cmt}[1]{}
  \newcommand{\bcmt}[1]{}
\fi

\title{Complete Riemannian manifolds admitting no complete Ricci flow}
\author{Luke T. Peachey}
\address{Institut f\"ur Mathematik, Freie Universit\"at Berlin, 14195 Berlin, Germany}
\email{l.peachey@fu-berlin.de}
\urladdr{www.lukepeachey.com}
\date{}


\begin{document}

\begin{abstract}
For every $n\geq3$ and $\eps>0$, we construct a smooth complete Riemannian metric on $\R\times S^{n-1}$ with curvature operator bounded below by $-\eps I$ and uniformly positive scalar curvature, from which no complete Ricci flow can emanate. The proof combines the recent pseudolocality theorem of Huang and Peng \cite{HP} with a local neck estimate, making rigorous a non-existence example proposed by Topping \cite{Topping}.
\end{abstract}

\maketitle
\vspace{-0.75\baselineskip}
\section{Introduction}

Given a smooth, connected, complete Riemannian manifold $(M^n,g_0)$, it is natural to ask whether one can evolve the metric by Ricci flow. More precisely, does there exist some $T>0$ and a smooth family of complete Riemannian metrics $g(t)$ on $M$, for $t\in[0,T]$, satisfying
$$\partial_t g(t)=-2\Ric_{g(t)},\quad g(0)=g_0?$$
When $M$ is closed, this is a classical result of Hamilton \cite{Hamilton}, which was subsequently extended by Shi \cite{Shi} to complete Riemannian manifolds with bounded curvature. When the curvature of the initial metric is unbounded, however, the existence theory becomes considerably more delicate. In dimension two, the work of Giesen and Topping \cite{GT} gives an affirmative answer without any curvature assumptions on the initial metric. In fact, even if the initial metric is incomplete, one can find a Ricci flow which is complete for every positive time in its domain of existence.

In higher dimensions, much of the existence theory for initial metrics of unbounded curvature has been developed under lower curvature bounds. Cabezas-Rivas and Wilking \cite{CRW} established short-time existence of a complete Ricci flow under the assumption of non-negative complex sectional curvature. In dimension three, it is conjectured that non-negative Ricci curvature suffices. Substantial progress towards this conjecture has been made in recent years: Lai \cite{Lai} established the existence of a smooth Ricci flow with non-negative Ricci curvature, although the evolving metrics are not known to be complete in general. Subsequently, Chau and Martens \cite{CM} established completeness of this flow under an additional volume growth assumption on the initial metric. Hochard \cite{Hochard} established short-time existence of a complete Ricci flow in dimension three under an arbitrary uniform lower bound on Ricci curvature, provided that the volumes of initial unit balls are uniformly bounded away from zero. It is therefore natural to ask whether, in the absence of such a non-collapsing assumption, non-negativity is essential, or whether a uniform lower bound on Ricci curvature (or even sectional curvature) might suffice.

That a uniform lower curvature bound alone should not suffice for short-time existence has long been anticipated. As remarked in \cite[p.~3154]{CRW}, a natural candidate for a non-existence example is a complete manifold constructed by joining together spherical cylinders of decreasing radii. In this direction, Chen and Gu \cite{CG} constructed a smooth complete three-dimensional Riemannian manifold admitting no complete $\kappa$-non-collapsed Ricci flow. Topping \cite[Example 4]{Topping} proposed that such a non-existence example could be constructed even under a uniform lower bound on Ricci curvature, and identified the lack of a pseudolocality theorem applicable in the presence of unbounded curvature as an obstacle to making this rigorous. However, the recent pseudolocality theorem of Huang and Peng \cite{HP} allows us to overcome this obstacle. 

\begin{thm}\label{thm:main}
For every $n\geq3$ and $\eps>0$, there exists a complete smooth Riemannian metric $g_\eps$ on $M:=\R\times S^{n-1}$ satisfying
\[
\Rm_{g_\eps}\geq-\eps I,\qquad R_{g_\eps}\geq1,
\]
where $I$ is the identity curvature operator, such that no smooth complete Ricci flow $g(t)$ on $M \times [0,T]$, with $T>0$ and $g(0)=g_\eps$, exists.
\end{thm}

To the author's knowledge, this is the first example
of a smooth, connected Riemannian manifold from which
no smooth Ricci flow, complete for every positive time,
can emanate. We emphasise that no symmetry, curvature bound or non-collapsing assumption is imposed on the hypothetical flow. In view of the aforementioned existence theorem of Giesen and Topping \cite{GT}, dimension three is the lowest dimension in which such a non-existence result is possible.

As a consequence of this theorem, consider any cone $\mathcal C$ of algebraic curvature operators in dimension $n\geq3$ which contains the cone of non-negative curvature operators. It follows that for any $\eps>0$, either condition
$$\Rm+\eps I\in\mathcal C, \quad \Rm+\eps R I\in\mathcal C,$$
is insufficient to guarantee the short-time existence of a complete Ricci flow. In this sense, the non-negative curvature hypotheses in the corresponding existence theorems and conjectures are sharp.

\subsection{Outline of the Proof}
The key analytic ingredient is the pseudolocality theorem of Huang and Peng \cite{HP}, which, when combined with the local maximum principle of Lee and Tam \cite{LT}, yields quantitative local $C^1$-control for small times. The initial metric is designed to contain a sequence of cylindrical domains with uniformly controlled geometry near their boundaries, and intervening necks whose length and scalar curvature tend to infinity. The local $C^1$-estimate ensures sufficient control near the boundaries of these regions for a common positive time. On the other hand, we bound the existence time for a smooth flow on these regions in terms of the scalar curvature and length of the initial necks. This bound tends to zero along the sequence, yielding the desired contradiction.

\section{Short-time $C^1$-Control}

We first show that local bounds on the initial curvature and injectivity radius yield quantitative $C^1$-control of the evolving metrics for a uniform positive time.

\begin{lem}\label{lem:local}
Fix $n\geq2$ and constants $r,i_0,K>0$. There exist $\tau,C>0$, depending only on $n,r,i_0,K$, with the following property: let $(M^n,g(t))$, $t\in[0,T]$, be a smooth complete Ricci flow. Suppose for some $p \in M$ that $|\Rm_{g(0)}|_{g(0)}\leq K$ and $\inj_{g(0)}\geq i_0$ on the ball $B_{g(0)}(p,8r)$. Then
$$|g(t)-g(0)|_{g(0)}\leq Ct,\quad |\nabla^{g(t)}-\nabla^{g(0)}|_{g(0)}\leq C\sqrt t,$$
on $B_{g(0)}(p,r)\times[0,T\wedge\tau]$. In particular, we have the local $C^1$-estimate
$$\|g(t)-g(0)\|_{C^1(B_{g(0)}(p,r),g(0))}\leq C\sqrt t, \quad \forall t \in [0,T \wedge \tau].$$ 
\end{lem}

\begin{proof}
By parabolic rescaling, we may assume that $r=1$. Throughout the proof, the constants $\tau,C>0$ depend only on $n,i_0,K$ and may be decreased and increased, respectively. We use the shorthand notation $B(p,r):= B_{g(0)}(p,r)$. By the initial curvature and injectivity radius bounds, the pseudolocality theorem of Huang--Peng \cite[Corollary 5.4]{HP} applies to give
\begin{equation}\label{eq:pseudo}
|\Rm_{g(t)}|_{g(t)}\leq t^{-1}
\quad\text{on }B(p,4)\times(0,T\wedge\tau].
\end{equation}
We improve this to a uniform curvature bound using the local maximum principle of Lee--Tam. Recall that
$$(\partial_t-\Delta_{g(t)})|\Rm|\leq c_n|\Rm|^2,$$
wherever $|\Rm|>0$. Note that the function $F(t):=K/(1-c_nKt)$ solves the ODE $F'=c_nF^2$ exactly. Therefore, we may consider the auxiliary function $\varphi:=|\Rm|-F(t)$, which satisfies $\varphi(\cdot,0) \leq 0$ on $B(p,4)$, and
$$(\partial_t-\Delta_{g(t)})\varphi\leq L\varphi, \quad L:=c_n(|\Rm|+F),$$
wherever $\varphi>0$. Reducing $\tau$ so that $F\leq2K$ and $tF\leq1$, we obtain a dimensional constant $\alpha>0$ for which
$$\Ric_{g(t)},\varphi,L\leq\frac{\alpha}{t}, \quad \text{on } B(p,4) \times (0,T \wedge \tau].$$

We may therefore apply the maximum principle \cite[Theorem 1.1]{LT} to $\varphi$ restricted on the ball $B(p,4)$. That is, for some fixed $\ell>\alpha+1$, after reducing $\tau$ if necessary, we obtain $\varphi\leq t^\ell$, and hence 
$$|\Rm_{g(t)}|_{g(t)}\leq C \quad \text{on} \quad B(p,2)\times[0,T\wedge\tau].$$

Integrating the Ricci flow equation gives the uniform equivalence of the metrics
\[
e^{-Ct}g(0)\leq g(t)\leq e^{Ct}g(0),\qquad
|g(t)-g(0)|_{g(0)}\leq Ct,
\]
on this same region. By Shi's local derivative estimates (see, for example, \cite[Theorem 3.27]{MT}), after reducing $\tau$ if necessary,
\[
|\nabla^{g(t)}\Rm_{g(t)}|_{g(t)}\leq Ct^{-1/2}
\quad\text{on } B(p,1)\times(0,T\wedge\tau].
\]
The variation formula for the connection along the Ricci flow is
$$g((\partial_t\nabla)_XY,Z)
=(\nabla_Z\Ric)(X,Y)-(\nabla_X\Ric)(Y,Z)-(\nabla_Y\Ric)(X,Z).$$
In particular, $|\partial_t\nabla|_{g(t)}\leq3|\nabla\Ric|_{g(t)}\leq C|\nabla\Rm|_{g(t)}$. Combining this with Shi's estimate and the uniform equivalence of the metrics gives
$$|\nabla^{g(t)}-\nabla^{g(0)}|_{g(0)}
\leq C\int_0^t s^{-1/2}\,ds\leq C\sqrt t.$$
Finally, by metric compatibility and again the uniform equivalence of the metrics, one has
$$|\nabla^{g(0)}(g(t)-g(0))|_{g(0)}
=|\nabla^{g(0)}g(t)|_{g(0)}
\leq C|\nabla^{g(t)}-\nabla^{g(0)}|_{g(0)}
\leq C\sqrt t.$$
This completes the proof.
\end{proof}

\section{A Neck Estimate}
Given a sufficiently long neck of large positive scalar curvature, one expects the Ricci flow to develop a singularity on a timescale determined by the scalar curvature of the neck. The following estimate makes this intuition precise under suitable boundary conditions and does not even require the ambient flow to be complete.

\begin{lem}\label{lem:scal obst}
Let $(M^n,g(t))$, $t\in[0,T]$, be a smooth Ricci flow with $T>0$, and let $\Omega\Subset M$ be a compact connected domain with smooth boundary. Suppose that
\begin{enumerate}[label=(\roman*)]
\item $R_{g(t)}\geq0$ on $\Omega\times[0,T]$;
\item With respect to the outward unit normal, the mean curvature of the boundary satisfies $H_{g(t)} \geq0$ on $\partial\Omega \times [0,T]$;
\item there exist disjoint closed sets $E^\pm\subset\Omega$, so that $\partial\Omega^\pm:=\partial\Omega\cap E^\pm$ are both non-empty and $\partial\Omega=\partial\Omega^-\sqcup\partial\Omega^+$.
\end{enumerate}
Then, for every $t\in[0,T]$, we have the inequality
$$\mathcal R_0 \cdot t\left(1-\frac{8t}{d_0^2}\right)\leq \frac n2,$$
where $d_0$ denotes the intrinsic $g(0)$-distance in $\Omega$ between $E^-$ and $E^+$, and
\[
\mathcal R_0:=\inf_{\Omega\setminus(E^-\cup E^+)}R_{g(0)}.
\]

In particular, $\mathcal R_0 \cdot \min\left\{T,\frac{d_0^2}{16}\right\}\leq n$.
\end{lem}

\begin{proof}
Fix $L>2d_0^{-1}$. Writing $\rho(x)$ for the intrinsic $g(0)$-distance in $\Omega$ from $x$ to $E^-$, consider the Lipschitz function
$$\rho_\delta(x):=\max\left\{-1,\min\left\{1,-1+\frac{2(\rho(x)-\delta)}{d_0-2\delta}\right\}\right\}.$$

For sufficiently small $\delta>0$, this function is identically $\pm1$ on neighbourhoods of $E^\pm$, and has Lipschitz constant $2/(d_0-2\delta) < L$. Mollifying, we obtain a smooth function $u_0:\Omega\to[-1,1]$ which is identically $\pm1$ on smaller neighbourhoods of $E^\pm$, and satisfies $|\nabla^{g(0)}u_0|_{g(0)}\leq L$. Next, we solve the Dirichlet problem
\begin{equation*}
\begin{cases}
\partial_t u =\Delta_{g(t)}u &:\text{in }\Omega^\circ\times(0,T],\\
u=\pm1 &:\text{on }\partial\Omega^\pm\times[0,T],\\
u(\cdot,0)=u_0 &:\text{on }\Omega.
\end{cases}
\end{equation*}
Since $u_0$ is locally constant near $\partial\Omega$,
the compatibility conditions are satisfied to all orders,
and standard parabolic theory yields a solution
$u\in C^\infty(\Omega\times[0,T])$. In particular, it follows that $ \partial_t u = \Delta_{g(t)}u$ everywhere in $\Omega \times [0,T]$. By the maximum principle, we have the global bound $|u|\leq1$.

\begin{claim}
$$ \sup_{\Omega} |\nabla^{g(t)} u(\cdot,t)|_{g(t)} \leq L, \quad \forall t \in [0,T].$$
\end{claim}
\begin{proof}[Proof of Claim]
We have the inequality for $t=0$. The Bochner formula along the Ricci flow gives the evolution equation
$$(\partial_t - \Delta_{g(t)})|\nabla u|^2=-2|\nabla^2u|^2\leq 0.$$
If $\nu_t$ denotes the outward unit normal to $\partial\Omega$ at time $t$, then the Dirichlet boundary conditions imply
$$\nabla u=(\partial_{\nu_t}u)\nu_t,\qquad
0=\partial_tu=\Delta_{g(t)}u
=\nabla^2u(\nu_t,\nu_t)+H\partial_{\nu_t}u,$$
on $\partial\Omega$. Consequently, the normal derivative on $\partial \Omega$ satisfies
$$\partial_{\nu_t}|\nabla u|^2
=2\nabla^2u(\nu_t,\nabla u)=-2H|\nabla u|^2\leq0.$$
The claim therefore follows from the parabolic maximum
principle with Neumann boundary inequality.
\end{proof}
Next, motivated by the evolution inequality
$(\partial_t-\Delta)R = 2|\Ric|^2\geq\frac2n R^2$, we consider
the auxiliary function
$$S:=\frac{R}{1+\frac2n tR}.$$
Note that $S \in \left[0,\frac{n}{2t}\right)$ for $t>0$. A direct computation yields
$$ (\partial_t-\Delta) S
=\frac{2|\Ric|^2-\frac2n R^2}{(1+\frac2n tR)^2}
+\frac{\frac4n t|\nabla R|^2}{(1+\frac2n tR)^3} \geq0.$$
On the other hand, the function $W:=\mathcal R_0(1-u^2-2L^2t)$ satisfies 
$$(\partial_t-\Delta)W=2\mathcal R_0(|\nabla u|^2-L^2)\leq0.$$ 
By the definition of $\mathcal R_0$ and the choice of $u_0$, we have $W(\cdot,0) \leq S(\cdot,0)$ and $W\leq0\leq S$ along $\partial\Omega$. The maximum principle therefore yields $W\leq S$ on all of $\Omega\times[0,T]$. Since $\Omega$ is connected, it follows from the boundary conditions that the zero set of $u(\cdot,t)$ is non-empty for every $t\in[0,T]$. Evaluating this inequality at a zero of $u(\cdot,t)$, for any $t>0$, we obtain
$$\mathcal R_0(1-2L^2t)\leq\max_\Omega S(\cdot,t)\leq\frac n{2t}.$$
Sending $L \downarrow \frac2{d_0}$ yields the first assertion, and taking $t=\min\{T,d_0^2/16\}$ in the first assertion gives the second assertion.
\end{proof}

\section{Constructing the Metric}
\begin{lem}\label{lem:cylinder}
For every $n\geq3$ and $\eps>0$, there exists a smooth
complete Riemannian metric $g_\eps$ on the cylinder
$M:=\R\times S^{n-1}$, with
$$\Rm_{g_\eps}\geq-\eps I,\quad R_{g_\eps}\geq1.$$
Moreover, there exist pairwise disjoint compact domains
$\Omega_j\Subset M$, each diffeomorphic to
$[0,1]\times S^{n-1}$, together with disjoint closed sets
$E_j^\pm\subset\Omega_j$, each containing precisely one
of the two boundary components of $\Omega_j$. Writing
$$\mathcal R_j:=
\inf_{\Omega_j\setminus(E_j^-\cup E_j^+)}R_{g_\eps},
\quad d_j:=d_{g_\eps}^{\Omega_j}(E_j^-,E_j^+),$$
where the latter denotes the intrinsic distance in
$\Omega_j$, we have $\mathcal R_j,d_j\to\infty$ as
$j\to\infty$.

Furthermore, the boundaries $\partial\Omega_j$ are
strictly mean-convex with respect to their outward unit
normals, and there exists $r_0>0$ such that the collars
$$U_j:=\bigcup_{p\in\partial\Omega_j}B_{g_\eps}(p,r_0),$$
admit isometries $\Phi_j:(U_1,g_\eps) \to (U_j,g_\eps)$, with $\Phi_j(\partial\Omega_1)=\partial\Omega_j$.
\end{lem}

\begin{proof}
For the closed set $D:=(-\infty,0]\cup\{2^j:j\in\N_0\}$,
consider its distance function $\rho:=\text{dist}(\cdot,D)$. Choose a non-negative, even mollifier
$\eta\in C^\infty_c((-1/4,1/4))$, with $\int_\R\eta=1$,
and set $f:=\rho*\eta$.
Since $\rho$ is non-negative and $1$-Lipschitz, we have
$$f\geq0,\quad |f'|\leq1,\quad
|f''|\leq\|\eta'\|_{L^1}=:c_\eta.$$
Moreover, $|f-\rho|\leq\frac14$. Choose $\gamma>0$ sufficiently small so that
$$(c_\eta+1)\gamma^2\leq\eps,\quad
(2c_\eta+n)\gamma^2\leq \frac1{n-1},$$
and set $f_\eps(s):=f(\gamma s)$. The metric we consider is then the warped product
$$g_\eps:=ds^2+e^{-2f_\eps(s)}\sigma_{n-1}$$
on $\R\times S^{n-1}$, where $\sigma_{n-1}$ denotes the
unit round metric on $S^{n-1}$. By the formulae for
curvature in warped products, the curvature operator
has eigenvalues
\begin{align*}
K_\perp&=f_\eps''-(f_\eps')^2
\geq-(c_\eta+1)\gamma^2,\\
K_0&=e^{2f_\eps}-(f_\eps')^2
\geq e^{2f_\eps}-\gamma^2,
\end{align*}
with multiplicities $n-1$ and $\frac{(n-1)(n-2)}2$,
respectively. By our choice of $\gamma$, we therefore
have $\Rm_{g_\eps}\geq-\eps I$ and
\begin{align*}
R_{g_\eps}
&=2(n-1)K_\perp+(n-1)(n-2)K_0\\
&\geq (n-1)(n-2)e^{2f_\eps}
-(n-1)(2c_\eta+n)\gamma^2\\
&\geq (n-1)(n-2)e^{2f_\eps}-1
\geq1.
\end{align*}

For each $j\in\N$, let $a_j:=2^{j+2}$ and define
$$x_j^-:=\gamma^{-1}(a_j+1),\quad
x_j^+:=\gamma^{-1}(2a_j-1).$$
Consider the pairwise disjoint cylindrical domains
$\Omega_j:=[x_j^-,x_j^+]\times S^{n-1}$.
To specify the necks with large scalar curvature, we also define
$$y_j^-:=\frac{5a_j}{4\gamma},\quad
y_j^+:=\frac{7a_j}{4\gamma},$$
and let
$$E_j^-:=[x_j^-,y_j^-]\times S^{n-1},\quad
E_j^+:=[y_j^+,x_j^+]\times S^{n-1}.$$

\begin{figure}[htbp]
    \centering
\begin{tikzpicture}[x=0.96cm,y=0.92cm,>=stealth,font=\small]

  \def\upperprofile{(-.35,.67)
    .. controls (-.18,.79) and (-.08,.82) .. (0,.82)
    .. controls (.18,.82) and (.32,.62) .. (.45,.50)
    .. controls (.92,.20) and (1.45,.21) .. (2,.21)
    .. controls (2.55,.21) and (3.08,.20) .. (3.55,.50)
    .. controls (3.68,.62) and (3.82,.82) .. (4,.82)
    .. controls (4.18,.82) and (4.32,.62) .. (4.45,.50)
    .. controls (4.92,.20) and (5.45,.095) .. (5.75,.085)
    .. controls (6.25,.04) and (7.05,.055) .. (7.5,.055)
    .. controls (7.95,.055) and (8.75,.04) .. (9.25,.085)
    .. controls (9.55,.095) and (10.08,.20) .. (10.55,.50)
    .. controls (10.68,.62) and (10.82,.82) .. (11,.82)
    .. controls (11.18,.82) and (11.32,.62) .. (11.45,.50)
    .. controls (11.62,.39) and (11.78,.30) .. (11.96,.25)}

  \begin{scope}
    \clip \upperprofile -- (11.96,-.25)
    .. controls (11.78,-.30) and (11.62,-.39) .. (11.45,-.50)
    .. controls (11.32,-.62) and (11.18,-.82) .. (11,-.82)
    .. controls (10.82,-.82) and (10.68,-.62) .. (10.55,-.50)
    .. controls (10.08,-.20) and (9.55,-.095) .. (9.25,-.085)
    .. controls (8.75,-.04) and (7.95,-.055) .. (7.5,-.055)
    .. controls (7.05,-.055) and (6.25,-.04) .. (5.75,-.085)
    .. controls (5.45,-.095) and (4.92,-.20) .. (4.45,-.50)
    .. controls (4.32,-.62) and (4.18,-.82) .. (4,-.82)
    .. controls (3.82,-.82) and (3.68,-.62) .. (3.55,-.50)
    .. controls (3.08,-.20) and (2.55,-.21) .. (2,-.21)
    .. controls (1.45,-.21) and (.92,-.20) .. (.45,-.50)
    .. controls (.32,-.62) and (.18,-.82) .. (0,-.82)
    .. controls (-.08,-.82) and (-.18,-.79) .. (-.35,-.67) -- cycle;
    \fill[black!4] (-.5,-1) rectangle (12.1,1);
    \fill[blue!15] (4.45,-1) rectangle (10.55,1);
    \fill[blue!35] (5.75,-1) rectangle (9.25,1);
    \draw[gray,densely dashed,thin] (-.4,0)--(12.1,0);
  \end{scope}

  \draw[thick,line cap=round] \upperprofile;
  \begin{scope}[yscale=-1]
    \draw[thick,line cap=round] \upperprofile;
  \end{scope}

  \foreach \x in {.45,3.55,4.45,10.55}{
    \draw[blue!55!black,thin,dashed] (\x,.50) arc[start angle=90,end angle=-90,x radius=.10,y radius=.50];
    \draw[blue!55!black,semithick] (\x,.50) arc[start angle=90,end angle=270,x radius=.10,y radius=.50];
  }

  \draw[thin] (4.45,.93) -- (4.45,1.03) -- (10.55,1.03) -- (10.55,.93);
  \node[above=2pt] at (7.5,1.03) {$\Omega_j$};

  \draw[thin,gray] (4.45,-.5)--(4.45,-.88);
  \draw[thin,gray] (10.55,-.5)--(10.55,-.88);
  \draw[thin,gray,densely dashed] (5.75,-.085)--(5.75,-.88);
  \draw[thin,gray,densely dashed] (9.25,-.085)--(9.25,-.88);

 \foreach \x/\lab in {4.45/x_j^-,5.75/y_j^-,9.25/y_j^+,10.55/x_j^+}{
  \node[below=9pt] at (\x,-.88) {$\lab$};
}

  \draw[thin] (4.45,-1.18) -- (4.45,-1.28)
  -- (5.75,-1.28) -- (5.75,-1.18);
\node[below=2pt] at (5.10,-1.28) {$E_j^-$};

\draw[<->,thin] (5.8,-1.28)--(9.2,-1.28)
  node[midway,below=2pt] {$d_j$};

\draw[thin] (9.25,-1.18) -- (9.25,-1.28)
  -- (10.55,-1.28) -- (10.55,-1.18);
\node[below=2pt] at (9.90,-1.28) {$E_j^+$};

  \node[above,align=center,font=\footnotesize] at (7.5,.24) {large scalar curvature};
  \draw[->,thin] (-.35,-.88)--(3.65,-.88) node[right] {$s$};

\end{tikzpicture}
\caption{Schematic of the neck regions.}
\label{fig:warped-product}
\end{figure}
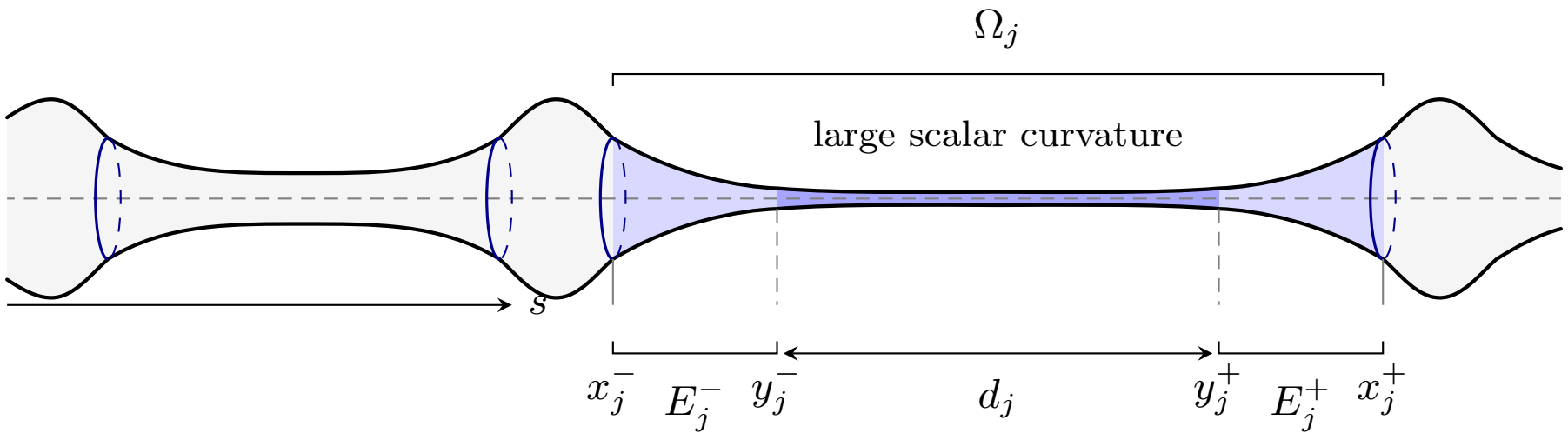

From the warped product structure of $g_\eps$,
it follows that
$$d_j=y_j^+-y_j^-=\frac{a_j}{2\gamma}\to\infty.$$
On the other hand, since
$\rho\geq a_j/4$ on $[5a_j/4,7a_j/4]$,
it follows from $|f-\rho|\leq\frac14$ that
$$f_\eps\geq\frac{a_j-1}{4}
\quad\text{on }\Omega_j\setminus(E_j^-\cup E_j^+),$$
and thus
$$\mathcal R_j\geq(n-1)(n-2)
\exp\left(\frac{a_j-1}{2}\right)-1\to\infty.$$

Finally, since affine functions are invariant under
convolution with $\eta$, we have
$$f(a_j+1+u)=1+u,\quad f(2a_j-1+u)=1-u,$$
for $|u|<1/2$. Setting $r_0:=(2\gamma)^{-1}$,
the collars are given by
$$U_j=\bigcup_{\pm}(x_j^\pm-r_0,x_j^\pm+r_0)
\times S^{n-1}.$$
Up to translations and reflections in the radial
coordinate, the metric on each component of $U_j$
is precisely
$$du^2+e^{-2+2\gamma u}\sigma_{n-1},$$
where $\{u=0\}$ corresponds to the boundary and $\partial_u$ to its outward unit normal. Consequently, there exist isometries
$\Phi_j:(U_1,g_\eps)\to(U_j,g_\eps)$ satisfying
$\Phi_j(\partial\Omega_1)=\partial\Omega_j$.
Moreover, by the formula for mean
curvature in a warped product
$$H_{g_\eps}(\partial\Omega_j)=(n-1)\gamma>0.$$
This completes the proof.
\end{proof}

\begin{proof}[Proof of Theorem \ref{thm:main}]
Let $g_\eps$ be the metric on $M = \R \times S^{n-1}$ constructed in Lemma \ref{lem:cylinder},
and suppose that there exists a complete smooth Ricci flow $g(t)$ on $M \times [0,T]$, with $g(0)=g_\eps$, for some $T>0$. Since $R_{g_\eps}\geq1$, Chen's scalar curvature lower bound \cite[Corollary 2.3(i)]{Chen} gives $R_{g(t)}\geq0 $ for every $t \in [0,T]$.

Using the isometries $\Phi_j$ from Lemma
\ref{lem:cylinder}, the initial curvature and injectivity
radius bounds required by Lemma \ref{lem:local} hold
uniformly on sufficiently small neighbourhoods of the
boundaries $\partial\Omega_j$. Applying Lemma
\ref{lem:local}, we therefore obtain constants
$\tau,C>0$, independent of $j$, such that
$$
\|\Phi_j^*g(t)-g_\eps\|_{C^1(V_1,g_\eps)}
\leq C\sqrt t,\quad t\in[0,T\wedge\tau],
$$
where $V_1 \Subset U_1$ is a fixed neighbourhood of
$\partial\Omega_1$. Since $\partial\Omega_1$ is strictly mean-convex, and the mean curvature of a fixed hypersurface depends continuously on the ambient metric in the $C^1$-topology, after possibly reducing $\tau$ we have
$$H_{g(t)}(\partial\Omega_j)>0,\quad
\forall j\in\N, \ \forall t\in[0,T\wedge\tau].$$

Applying Lemma \ref{lem:scal obst} to each $\Omega_j$
on the time interval $[0,T\wedge\tau]$, we obtain
$$
\mathcal R_j \cdot \min\left\{T\wedge\tau,\frac{d_j^2}{16}\right\} \leq n.
$$
But $\mathcal R_j,d_j\to\infty$ as $j\to\infty$, which is a contradiction. This completes the proof of Theorem~\ref{thm:main}.
\end{proof}

\section*{Declarations}
No artificial intelligence tools were used to develop the arguments or substantive content of this work. Artificial intelligence was utilised solely for editorial assistance and generating TikZ figures, with all outputs reviewed and verified by the author.

\bibliographystyle{amsalpha}
\bibliography{references}

@article{Chen,
  author  = {Chen, Bing-Long},
  title   = {Strong uniqueness of the {Ricci} flow},
  journal = {J. Differential Geom.},
  volume  = {82},
  number  = {2},
  pages   = {363--382},
  year    = {2009},
  doi     = {10.4310/jdg/1246888488},
  eprint  = {0706.3081},
  archivePrefix = {arXiv}
}

@misc{HP,
  author  = {Huang, Shaochuang and Peng, Zhuo},
  title   = {Local entropy and pseudolocality for complete {Ricci} flows},
  year    = {2026},
  note    = {Preprint, arXiv:2612.05623},
  eprint  = {2612.05623},
  archivePrefix = {arXiv},
  primaryClass = {math.DG},
  url     = {https://arxiv.org/abs/2612.05623}
}

@article{LT,
  author  = {Lee, Man-Chun and Tam, Luen-Fai},
  title   = {Some local maximum principles along {Ricci} flows},
  journal = {Canad. J. Math.},
  volume  = {74},
  number  = {2},
  pages   = {329--348},
  year    = {2022},
  doi     = {10.4153/S0008414X20000772},
  eprint  = {2005.03189},
  archivePrefix = {arXiv}
}

@book{MT,
  author    = {Morgan, John and Tian, Gang},
  title     = {Ricci flow and the {Poincar\'e} conjecture},
  series    = {Clay Mathematics Monographs},
  volume    = {3},
  publisher = {American Mathematical Society; Clay Mathematics Institute},
  address   = {Providence, RI; Cambridge, MA},
  year      = {2007},
  eprint    = {math/0607607},
  archivePrefix = {arXiv}
}

@incollection{Topping,
  author    = {Topping, Peter M.},
  title     = {Ricci flow and {Ricci} limit spaces},
  booktitle = {Geometric Analysis},
  series    = {Lecture Notes in Mathematics},
  volume    = {2263},
  pages     = {79--112},
  publisher = {Springer, Cham},
  year      = {2020},
  doi       = {10.1007/978-3-030-53725-8_3},
  eprint    = {1904.11375},
  archivePrefix = {arXiv}
}

@article{CRW,
  author  = {Cabezas-Rivas, Esther and Wilking, Burkhard},
  title   = {How to produce a {Ricci} flow via {Cheeger--Gromoll} exhaustion},
  journal = {J. Eur. Math. Soc. (JEMS)},
  volume  = {17},
  number  = {12},
  pages   = {3153--3194},
  year    = {2015},
  doi     = {10.4171/JEMS/582},
  eprint  = {1107.0606},
  archivePrefix = {arXiv}
}

@article{CG,
  author  = {Chen, Bing-Long and Gu, Hui-Ling},
  title   = {An example of nonexistence of {$\kappa$}-solutions to the {Ricci} flow},
  journal = {J. Math. Study},
  volume  = {49},
  number  = {1},
  pages   = {1--12},
  year    = {2016},
  doi     = {10.4208/jms.v49n1.16.01}
}

@article{CM,
  author  = {Chau, Albert and Martens, Adam},
  title   = {Pseudolocality and completeness for nonnegative {Ricci} curvature limits of {3D} singular {Ricci} flows},
  journal = {Math. Z.},
  volume  = {307},
  number  = {4},
  pages   = {Paper No. 63},
  year    = {2024},
  doi     = {10.1007/s00209-024-03524-6},
  eprint  = {2307.08088},
  archivePrefix = {arXiv}
}

@article{Lai,
  author  = {Lai, Yi},
  title   = {Producing {3D} {Ricci} flows with nonnegative {Ricci} curvature via singular {Ricci} flows},
  journal = {Geom. Topol.},
  volume  = {25},
  number  = {7},
  pages   = {3629--3690},
  year    = {2021},
  doi     = {10.2140/gt.2021.25.3629},
  eprint  = {2004.05291},
  archivePrefix = {arXiv}
}

@article{GT,
  author  = {Giesen, Gregor and Topping, Peter M.},
  title   = {Existence of {Ricci} flows of incomplete surfaces},
  journal = {Comm. Partial Differential Equations},
  volume  = {36},
  number  = {10},
  pages   = {1860--1880},
  year    = {2011},
  doi     = {10.1080/03605302.2011.558555},
  eprint  = {1007.3146},
  archivePrefix = {arXiv}
}

@article{Shi,
  author  = {Shi, Wan-Xiong},
  title   = {Deforming the metric on complete {Riemannian} manifolds},
  journal = {J. Differential Geom.},
  volume  = {30},
  number  = {1},
  pages   = {223--301},
  year    = {1989},
  doi     = {10.4310/jdg/1214443292}
}

@article{Hamilton,
  author  = {Hamilton, Richard S.},
  title   = {Three-manifolds with positive {Ricci} curvature},
  journal = {J. Differential Geom.},
  volume  = {17},
  number  = {2},
  pages   = {255--306},
  year    = {1982},
  doi     = {10.4310/jdg/1214436922}
}

@misc{Hochard,
  author  = {Hochard, Raphael},
  title   = {Short-time existence of the {Ricci} flow on complete, non-collapsed {$3$}-manifolds with {Ricci} curvature bounded from below},
  year    = {2016},
  note    = {Preprint, arXiv:1603.08726},
  eprint  = {1603.08726},
  archivePrefix = {arXiv},
  primaryClass = {math.DG}
}
\end{document}